\documentclass{article}
\usepackage{amsfonts, amssymb}
\usepackage{amsmath}
\usepackage{amsthm}
\usepackage{graphicx}
\usepackage{tikz}

\usetikzlibrary{fit}

\usepackage{color}
   \definecolor{cites}{rgb}{0.50 , 0.00 , 0.00}
   \definecolor{urls} {rgb}{0.00 , 0.00 , 0.50}
   \definecolor{links}{rgb}{0.00 , 0.00 , 0.50}
\definecolor{sccol}{rgb}{0,0,0.5}

\usepackage{enumitem}

\usepackage{hyperref}
\hypersetup{
      colorlinks=true,
      citecolor=cites,
      urlcolor=urls,
      linkcolor=links,
      pdftitle={Localisation of pseudospectra on groups},
      pdfauthor={Simon N. Chandler-Wilde, Marko Lindner, Christian Seifert},
      pdfstartview=FitH,
      bookmarksopen=false
}

\usepackage{soul}

\newcommand\C{{\mathbb C}}

\newcommand\N{{\mathbb N}}
\newcommand\I{{\mathbb I}}

\newcommand\R{{\mathbb R}}
\newcommand\W{{\mathcal W}}
\newcommand\w{{w}}
\newcommand\Z{{\mathbb Z}}

\newcommand\eps{{\varepsilon}}

\newcommand\specn{{\rm spec}}
\newcommand\speps{{\rm spec}_\eps}

\newcommand\Specn{{\rm Spec}}
\newcommand\Spec{{\rm Spec}\,}
\newcommand\Speps{{\rm Spec}_\eps}

\newcommand\dist{{\rm dist}}

\newcommand\clos{{\rm clos\,}}

\newcommand\supp{{\rm supp\,}}
\newcommand\im{{\rm im\,}}
\newcommand\spn{{\rm span}}
\newcommand{\1}{\mathbf{1}}
\newcommand\bfx{{\bf x}}
\newcommand\bfy{{\bf y}}
\newcommand\BO{{\rm BO}}

\newtheorem{theorem}{Theorem}[section]
\newtheorem{lemma}[theorem]{Lemma}
\newtheorem{corollary}[theorem]{Corollary}

\newenvironment{remark}
 {\par\noindent\refstepcounter{theorem}{\bf Remark \thetheorem\ }}
 {\raisebox{1mm}{\framebox{}}\par\pagebreak[2]}

\newcommand\Proofend{\rule{2mm}{2mm}}

\renewenvironment{proof}
 {\par\noindent{\bf Proof.}}
 {\Proofend\par\pagebreak[2]}

\numberwithin{equation}{section}
\numberwithin{figure}{section}

\begin{document}

\title{\bf Localisation of pseudospectra on finitely generated abelian groups via periodisation}
\author{
{\sc Marko Lindner}\quad and\quad {\sc Christian Seifert}}
\date{\today}
\maketitle
\begin{quote}
\renewcommand{\baselinestretch}{1.0}
\footnotesize {\sc Abstract.}
We study the pseudospectra of bounded operators $A$ on $\ell^2(G)$, where $G$ is a finitely generated abelian group and $A$ has a certain decay property of Wiener type. Precisely, we enclose the pseudospectrum of $A$, with error-control, via a union of pseudospectra of finite and moderately sized ``local patches'' of $A$. These local patches are formed by finite two-sided truncations of $A$ with a periodic boundary condition on one of the truncations. For $G=\Z$, this is termed the $\pi$-method in our previous paper ``On spectral inclusion sets and computing the spectra and pseudospectra of bounded linear operators'' [J. Spectr. Theory 14 (2024), 719–804], that we hereby  generalise. At the same time we extend the results from our other previous paper ``Localisation of pseudospectra on discrete groups'' [arXiv:2607.29354] from the so-called $\tau_1$ and $\tau$-methods on $\ell^2(G)$ to this $\pi$-method.

Because the concept of periodisation is easier to implement for $G=\Z^d$, we start with that case. Via the fundamental theorem for finitely generated abelian groups, $G\cong \Z^d\oplus H$, we generalise from there.
\end{quote}

\noindent
{\it Mathematics subject classification (2020):} Primary 47A10; Secondary 47B28, 47B36, 46E40.\\
{\it Keywords:} $p$-Wiener algebra, pseudospectrum, localisation, periodisation

\section{Introduction}

Let $A$ be a bounded linear operator on $\ell^2(G,Y)$, the $\ell^2$ space over a finitely generated abelian group $G$ with values in a Banach space $Y$. The operator $A$ can be thought of as $G\times G$ matrix with entries in $L(Y)$. We impose a Wiener condition on our operator $A$ which translates to a summability condition on the diagonals of that matrix, being satisfied, for example, in the simple case of a matrix with just finitely many nonzero diagonals.

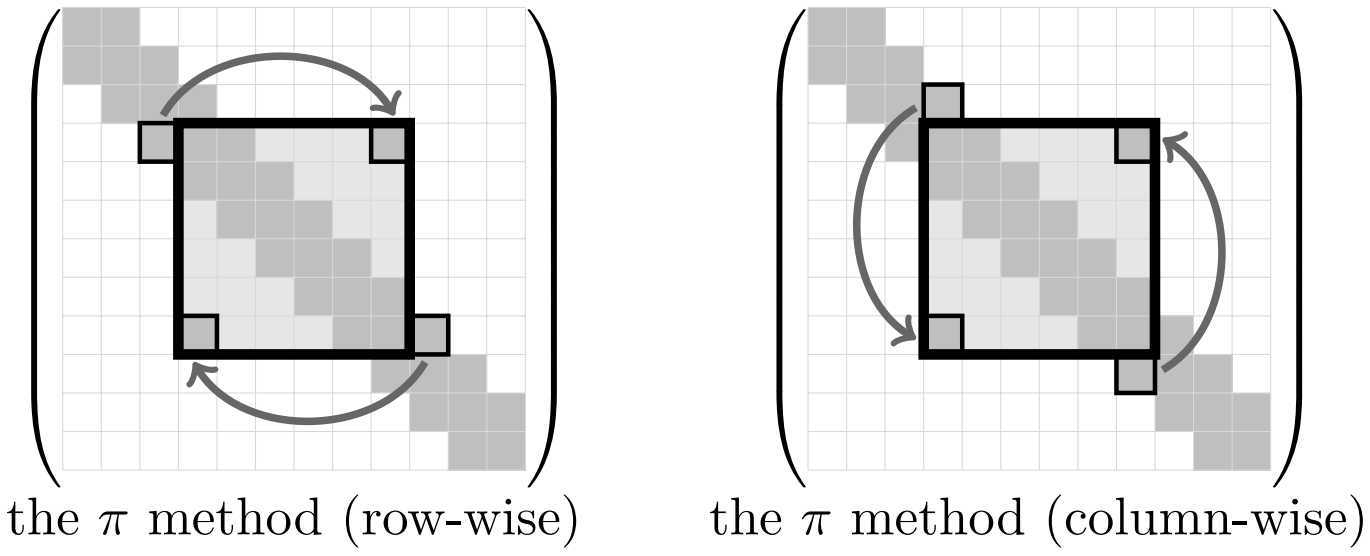
\begin{figure}[h]
\centering
\begin{tabular}{cp{0mm}c}
$
\begin{pmatrix}
\begin{tikzpicture}[scale=0.51]
\fill[gray!20] (1.5,4.5) rectangle ++(3,-3);
\foreach \k in {0,0.5,...,5}
  \fill[gray!50] (\k,6-\k) rectangle ++(1.0,-1.0);
\fill[gray!50] (4.5,4.5) rectangle ++(-0.5,-0.5);
\fill[gray!50] (1.5,1.5) rectangle ++(0.5,0.5);
\draw[gray!30,very thin,step=0.5cm] (0,0) grid (6,6);
\draw[black,line width=0.3mm] (4.5,4.5) rectangle ++(-0.5,-0.5);
\draw[black,line width=0.3mm] (1.5,1.5) rectangle ++(0.5,0.5);
\draw[black,line width=0.3mm] (4.5,1.5) rectangle ++(0.5,0.5);
\draw[black,line width=0.3mm] (1.5,4.5) rectangle ++(-0.5,-0.5);
\draw[,line width=0.7mm] (1.5,4.5) rectangle ++(3,-3);
\draw[->,black!60,line width=0.5mm] (4.7,1.4) to[bend angle=-60,bend right] ++(-3,0);
\draw[->,black!60,line width=0.5mm] (1.3,4.6) to[bend angle=-60,bend right] ++(3,0);
\end{tikzpicture}
\end{pmatrix}
$
&&
$
\begin{pmatrix}
\begin{tikzpicture}[scale=0.51]
\fill[gray!20] (1.5,4.5) rectangle ++(3,-3);
\foreach \k in {0,0.5,...,5}
  \fill[gray!50] (\k,6-\k) rectangle ++(1.0,-1.0);
\fill[gray!50] (4.5,4.5) rectangle ++(-0.5,-0.5);
\fill[gray!50] (1.5,1.5) rectangle ++(0.5,0.5);
\draw[gray!30,very thin,step=0.5cm] (0,0) grid (6,6);
\draw[black,line width=0.3mm] (4.5,4.5) rectangle ++(-0.5,-0.5);
\draw[black,line width=0.3mm] (1.5,1.5) rectangle ++(0.5,0.5);
\draw[black,line width=0.3mm] (4.5,1.5) rectangle ++(-0.5,-0.5);
\draw[black,line width=0.3mm] (1.5,4.5) rectangle ++(0.5,0.5);
\draw[,line width=0.7mm] (1.5,4.5) rectangle ++(3,-3);
\draw[->,black!60,line width=0.5mm] (1.4,4.7) to[bend angle=60,bend right] ++(0,-3);
\draw[->,black!60,line width=0.5mm] (4.6,1.3) to[bend angle=60,bend right] ++(0,3);
\end{tikzpicture}
\end{pmatrix}
$
\\
the $\pi$ method (row-wise)
&&
the $\pi$ method (column-wise)
\end{tabular}
\caption{The finite local patches $A_k$ that arise in the $\pi$-method for $G=\Z$, see \cite{CW.Heng.ML:JST}.} \label{fig:pi-matrices}
\end{figure}

Our aim is to compute enclosures of the pseudospectrum, and hence of the spectrum, of $A$, with error-control, by pseudospectra of finite matrices $A_k$ that we call local patches of $A$. In this paper, the patches are formed via the so-called $\pi$-method that consists of a finite window truncation on the input of $A$, another finite window truncation on the output of $A$ and a periodic boundary condition on one of the two truncations. Depending on which one it is, we speak, respectively, of the row-wise and the column-wise $\pi$-method, see Figure \ref{fig:pi-matrices} for the case when $G=\Z$.

The operator patches $A_k$ of $A$ and the truncations $x_k$ of an $x\in\ell^2(G,Y)$ are both labelled by the position $k\in G$ of the corresponding truncations. A key argument is to show that, for every $x\in\ell^2(G,Y)$, there is a (typically unknown) position $k\in G$, for which
\[
\text{the I/O ratio (sometimes also called the gain),}\quad \frac{\|A_kx_k\|}{\|x_k\|},\quad\text{of the patch $A_k$ at $x_k$}
\]
is within the $\delta$-neighborhood of
\[
\text{the I/O ratio,}\quad \frac{\|Ax\|}{\|x\|},\quad\text{of $A$ at $x$},
\]
where we can quantify the so-called truncation penalty $\delta\ge 0$ in terms of the size $n$ of the window in $G$ that is used to form the truncations.
Via the choice of a somewhat soft cut-off shape for the truncation $x\mapsto x_k$, one can further minimise $\delta$ as a function of $n$.

If $\eps>0$ and $x$ is a so-called $\eps$-pseudomode of $A$ for a pseudoeigenvalue $\lambda$, meaning that the I/O ratio $\|(A-\lambda I)x\|/\|x\|$ is smaller than $\eps$, then, for some $k\in G$, also $\|(A-\lambda I)_kx_k\|/\|x_k\|$ is smaller than $\eps+\delta$. This leads to our announced enclosure of the $\eps$-pseudospectrum of $A$ by a union of $(\eps+\delta)$-pseudospectra of the finite local patches $A_k$.

\medskip

{\bf Related work. }
The present work is a generalisation of the results on the $\pi$-method in \cite{CW.Heng.ML:JST}, where the case $G=\Z$ and mostly tri-diagonal or band operators were treated. Moreover, it also complements \cite{CW.ML.CS:locpseugroups} where two other truncation methods, the $\tau_1$- and the $\tau$-method have been discussed for general discrete groups, as well as \cite{BuLiWit26} where bounds on pseudospectra of a class of unbounded operators have been studied by localisation techniques.
Of course, the computation of the spectrum of an operator, or at least of bounds on the spectrum, is a highly relevant topic; just think of the interpretation of spectral values of a (self-adjoint) Schr\"odinger operator as energies in quantum mechanics, frequencies in vibrating objects, acoustics or general wave propagation, or in the context of stability of dynamical systems. However, for non-normal operators, the so-called pseudospectrum turns out to be the appropriate object to study in order to bound the spectrum \cite{TrefEmbBook}. Nevertheless, in infinite-dimensional situations, the computation of pseudospectra is highly non-trivial \cite{SCIshort, SCI, ColHan2023, Matt}, giving a need for some sort of approximation by finite-dimensional objects. See the introductions of \cite{CW.Heng.ML:JST,CW.ML.CS:locpseugroups,BuLiWit26} for references to lots of other related work.

\medskip

{\bf Outline of the paper. } In Section \ref{sec:tools} we explain the $p$-Wiener algebra of operators for $p\in[0,1]$ and in Section \ref{sec:spec} we introduce the so-called lower norm and its role in the description of spectra and pseudospectra. We review Laplacians on discrete graphs in Section \ref{sec:Laplacians} which will be a tool when minimising the penalty $\delta$ of the I/O ratios. We turn to finitely generated abelian groups in Section \ref{sec:fin_gen} and deduce that, by the fundamental theorem of finitely generated abelian groups, it suffices to consider the case $G=\Z^d$ (with adjusted space $Y$). We then turn to the row-wise $\pi$-method in Section \ref{sec:pi_Zd}.

Throughout the paper, let $(G,+)$ be a finitely generated abelian group; in particular $G$ is countable. We equip $G$ with the discrete topology and (the power set of $G$) with the counting measure such that $G$ becomes a metric measure space. Further, let $Y$ be a Banach space satisfying Globevnik's property, i.e.\ $Y$ is finite dimensional, or $Y$ or its dual space $Y^*$ is complex uniformly convex (see \cite[Definition 2.4(ii)]{Shargo08}); hence also $E:=\ell^2(G,Y)$ has Globevnik's property \cite{BoykoKadets}. Note that all Hilbert spaces have Globevnik's property.

\section{Band operators on countable abelian groups and the \texorpdfstring{$p$}{p}-Wiener algebras} \label{sec:tools}

We consider two basic classes of operators on $E=\ell^2(G,Y)$:
\begin{itemize}
\item For $b\in\ell^\infty(G,L(Y))$ let $M_b\colon E\to E$ be the operator of multiplication by $b$, given by $(M_bx)_i:= b_i x_i$ for all $i\in G$ and $x\in E$. We may also write $b\cdot x:=M_bx$ for $x\in E$.
\item For $j\in G$, let $V_j\colon E\to E$ be the operator of shift by $j\in G$, given by $(V_jx)_i=x_{i-j}$ for all $i\in G$ and $x\in E$. (We will use the same symbol $V_j$ for the shift by $j\in G$ on $\ell^2(G):= \ell^2(G,\C)$.)
\end{itemize}
We now form finite sum-products from these basic building blocks:
For a finite subset $J\subseteq G$ and a family $(b^{(j)})_{j\in J}$ in $\ell^\infty(G,L(Y))$, the operator
\begin{equation} \label{eq:A}
A := \sum_{j\in J}M_{b^{(j)}}V_j \in L(E)
\end{equation}
is called a \emph{band operator} on $E$. Let $\BO(E)\subseteq L(E)$ denote the set of all band operators on $E$.

For $p\in [0,1]$ and $A\in \BO(E)$, put
\[
\|A\|_{\W_p} := \sum_{j\in G}\|b^{(j)}\|_\infty^p <\infty,
\]
where we set $a^0:=\lim_{p\searrow 0} a^p$ for $a\geq 0$, meaning that $a^0=1$ for $a>0$ but $0^0=0$.

Note that $\|\cdot\|_{\W_p}$ is a Fr\'{e}chet metric (also called pseudonorm), and let the \emph{$p$-Wiener algebra}\footnote{Note that, by the subadditivity of the function $t\mapsto t^p$ on $\R_{\ge 0}$ for $p\in[0,1]$, the set $\ell^p(G,L(Y))$ is closed under addition, multiplication by scalars and convolution, so that $\W_p(E)$ is indeed an operator algebra for every $p\in [0,1]$.}
$\W_p(E)$ be the completion of $\BO(E)$ with respect to the corresponding metric induced by $\|\cdot\|_{\W_p}$. Then $\W_0(E) = \BO(E)$, $\W_p(E)\subseteq \W_{p'}(E)$ for all $0\leq p\leq p'\leq 1$, and $\W_1(E)$ is simply called the \emph{Wiener algebra}. We note that $A\in \W_p(E)$ if and only if
\begin{equation} \label{eq:AW}
A = \sum_{j\in G}M_{b^{(j)}}V_j
\end{equation}
for some sequence $(b^{(j)})_{j\in G}$ of coefficients in $\ell^\infty(G,L(Y))$ with $\|A\|_{\W_p} <\infty$.

For $A\in L(E)$ we denote by $A^*$ the Banach space dual of $A$, considered again in $L(E)$ (where we identify the Hilbert space $E$ with its dual); in particular $(\cdot)^*\colon L(E)\to L(E)$ is linear and the spectra of $A$ and $A^*$ agree.

\section{The lower norm and spectra and pseudospectra of operators}
\label{sec:spec}

For two subsets $T\subseteq \I \subseteq G$, and $A\in L(\ell^2(\I,Y))$ we define
\[
\nu_T(A)\ :=\ \inf\{\|Ax\|:x\in\ell^2(\I,Y),\ \|x\|=1,\ \supp x\subseteq T\},
\]
where, for $x=(x_i)_{i\in \I}\in\ell^2(\I,Y)$, the support of $x$ is defined by $\supp x:=\{i\in \I:\; x_i\ne 0\}$. Clearly, for $T\subseteq T'\subseteq \I$ we have
\[
\nu_{T}(A)\ \ge\ \nu_{T'}(A).
\]
Note that $\nu_T$ is $1$-Lipschitz; that is,
\[
|\nu_T(A)-\nu_T(B)|\ \le\ \|A-B\|
\]
for all $T\subseteq \I$ and $A,B\in L(\ell^2(\I,Y))$. We abbreviate $\nu_{\I}(A)=:\nu(A)$.
By, e.g.~\cite[Lemma 2.10]{HagLiSei},
\begin{equation} \label{eq:invnu}
\|A^{-1}\|^{-1}\ =\ \min\big(\,\nu(A),\nu(A^*)\,\big)\ =:\ \mu(A),
\end{equation}
where the
left hand side is interpreted as $\infty^{-1}=0$ if
$A$ is not invertible.

Let $\I\subseteq G$ and $A\in L(\ell^2(\I,Y))$.
By the singular case of \eqref{eq:invnu}, the \emph{spectrum of $A$} can be characterised via $\mu(\cdot)$:
\[
\Spec A := \{\lambda\in\C\ :\ A-\lambda I\text{ is not boundedly invertible}\} \stackrel{\eqref{eq:invnu}}= \{\lambda\in\C\ :\ \mu(A-\lambda I)=0\}.
\]
For $\eps>0$, the set
\begin{equation} \label{eq:speps}
\speps A\ :=\ \{\lambda\in\C\ :\ \mu(A-\lambda I)<\eps\}\ \stackrel{\eqref{eq:invnu}}=\ \{\lambda\in\C\ :\ \|(A-\lambda I)^{-1}\|>1/\eps\}
\end{equation}
is the \emph{open $\eps$-pseudospectrum of $A$}, while, for $\eps\ge 0$,
\begin{eqnarray}
\Speps A &:=& \{\lambda\in\C\ :\ \mu(A-\lambda I)\le\eps\}\label{eq:Speps}\\
&\stackrel{\eqref{eq:invnu}}=&
\left\{\begin{array}{cl}
\{\lambda\in\C\ :\ \|(A-\lambda I)^{-1}\|\ge 1/\eps\}&\text{if } \eps>0,\\[1mm]
\Spec A&\text{if } \eps=0
\end{array}\right. \nonumber
\end{eqnarray}
is the \emph{closed $\eps$-pseudospectrum of $A$}.

Note that $\speps A$ and $\Speps A$ are indeed open and closed sets, respectively, as they are the preimages of the open, respectively closed, sets $[0,\eps)$ and $[0,\eps]$ in $\R_{\ge 0}$ with respect to
the Lipschitz continuous function $\lambda\mapsto \mu(A-\lambda I)$. By \cite{Globevnik74,Globevnik76,Shargo08,Shargo09} it holds that
\begin{equation*}
\Speps A = \clos\speps A \quad \mbox{and} \quad \speps A = \mathrm{int}\, \Speps A, \qquad\eps>0.
\end{equation*}

\section{Laplacians on discrete graphs}
\label{sec:Laplacians}

For this section, let $G$ be a countable set which we equip with the discrete topology and counting measure.
Following \cite[Definiton~1.1]{KellerLenzWojciechowskiBook}, $(b,c)$ is called a {\sl graph} over $G$ if $b: G\times G\to [0,\infty)$ is symmetric, $b(k,k) = 0$ and $\sum_{\ell\in G} b(k,\ell) < \infty$ for all $k\in G$, and $c:G\to [0,\infty)$.

For a graph $(b,c)$ over $G$ let $\mathcal{Q}:=\mathcal{Q}_{b,c}: \mathcal{D}\times \mathcal{D}\to \R$ given by
\begin{align*}
    \mathcal{D} &\ :=\ \Bigl\{x\in C(G):\; \frac{1}{2} \sum_{k,\ell\in G} b(k,\ell)|x_k-x_\ell|^2 + \sum_{k\in G} c(k) |x_k|^2 < \infty\Bigr\},\\
    \mathcal{Q}(x,y) &\ :=\ \frac{1}{2} \sum_{k,\ell\in G} b(k,\ell)(x_k-x_\ell)(y_k - y_\ell) + \sum_{k\in G} c(k) x_k y_k  \quad(x,y\in \mathcal{D})
\end{align*}
be the energy form associated with $(b,c)$,
where
 $C(G)$ is the space of all (continuous) functions $x: G\to \R$.
 The restriction of $\mathcal{Q}$ to
$D:=\overline{C_c(G)}^{\|\cdot\|_{\mathcal{Q}}}\cap \mathcal{D}$, where $C_c(G)$ is the space of compactly (i.e.\ finitely) supported functions and $\|\cdot\|_{\mathcal{Q}}^2 = \|\cdot\|_2^2 + \mathcal{Q}(\cdot,\cdot)$, yields a form $Q:=Q_{b,c}$ on
$\ell^2(G)$
that provides an associated operator
 on $\ell^2(G)$, the {\sl Dirichlet Laplacian} $L:=L_{b,c}$ see \cite[p.~109]{KellerLenzWojciechowskiBook}. Note that
 $L$ is given by
\begin{align*}
    D(L) & = \{x\in D:\; \exists z\in\ell^2(G):\; \mathcal{Q}(x,y) = \langle z,y\rangle \quad(y\in D)\},\\
    L x_k & = \sum_{\ell\in G} b(k,\ell) (x_k-x_\ell) + c(k)x_k \quad(x\in D(L), k\in G).
\end{align*}

Following \cite[\S1.3]{KellerLenzWojciechowskiBook}, for $W\subseteq G$ finite we define $Q_W^{(D)}$ on $\ell^2(W)$ by $Q_W^{(D)}(x,y):=\mathcal{Q}(\iota_W x,\iota_W y)$, where $\iota_W: C(W) \to C(G)$ is the canonical embedding, i.e.\ the extension of $x$ by zero outside $W$. Then $Q_W^{(D)} = \mathcal{Q}_{b_W,c_W+d_W}$, where $b_W:=b|_{W\times W}$, $c_W:=c|_W$ and $d_W(k):=\sum_{\ell\in G\setminus W} b(k,\ell)$ for $k\in W$.
The non-negative self-adjoint operator $L_W^{(D)}$ associated with $Q_W^{(D)}$ is the {\sl Dirichlet Laplacian with respect to $W$}; see \cite[p.~118]{KellerLenzWojciechowskiBook}. We have
\begin{align*}
    D(L_W^{(D)}) & = \ell^2(W),\\
    L_W^{(D)} x_k & = \sum_{\ell\in W} b(k,\ell) (x_k-x_\ell) + \Bigl(c(k)+\sum_{\ell\in G\setminus W} b(k,\ell)\Bigr)x_k \quad(x\in \ell^2(W), k\in W).
\end{align*}

\section{Finitely generated abelian groups versus \texorpdfstring{$\Z^d$}{Zd}} \label{sec:fin_gen}

Thinking of our abelian group operation in $G$ as addition, put, for any finite set $F\subset G$,
\begin{equation} \label{eq:span}
\spn\, F\ :=\ \Big\{\ \sum_{f\in F}\alpha_f f\ :\ \alpha_f\in\Z\ \text{ for all }\ f\in F\ \Big\}\ \subset\ G.
\end{equation}
$G$ is called \emph{finitely generated} by $F$ if $G=\spn\, F$ for a finite $F\subset G$. Assume so, where $F=\{f_1,\dots,f_m\}\subset G$ is minimal in this respect.
For every $f\in F$, $\spn\{f\}$ is either a)~finite or b)~infinite, being isomorphic to $\Z$ in case~b).
Let $f_1,\dots,f_d$ be of case~b) and $f_{d+1},\dots,f_m$ of case~a).
Then, by the fundamental theorem of finitely generated abelian groups \cite[\S 9.7]{Cohn},
\begin{equation} \label{eq:fundthm}
G\ =\ \spn\{f_1,\dots,f_d\}\oplus \spn\{f_{d+1},\dots,f_m\}
\ \cong\ \Z^d\oplus \spn\{f_{d+1},\dots,f_m\}\ =:\ \Z^d\oplus H,
\end{equation}
where $d\in\N_0$ is called the \emph{rank} of $G$ and $H$ is a finite abelian group that is hence isomorphic to a sum of primary cyclic groups $\Z/q\Z$ with each $q\in\N$ being a power of a prime number. Note that, if $G$ is infinite then $d\ge 1$ since $H$ is just finite.

We conclude from \eqref{eq:fundthm} that, for any Banach space $Y$,
\begin{equation} \label{eq:l2G}
\ell^2(G,Y)\ \cong\ \ell^2(\Z^d\oplus H,Y)\ \stackrel\varphi\cong\ \ell^2(\Z^d,\ell^2(H,Y)),
\end{equation}
where $\varphi$ is the isomorphism
\[
\ell^2(\Z^d\oplus H,Y) \ni (x_{i+h})_{i\in \Z^d, h\in H}\ \mapsto\ \big((x_{i+h})_{h\in H}\big)_{i\in \Z^d}\in\ell^2(\Z^d,\ell^2(H,Y))
\]
that splits a function on the direct sum $\Z^d\oplus H$ into one on $\Z^d$ wrapped around one on $H$.

Via \eqref{eq:l2G} we can identify every operator $A$ on $E=\ell^2(G,Y)$ with an operator $\hat{A}$ on $\hat{E}=\ell^2(\Z^d,\hat{Y})$, where $\hat{Y}=\ell^2(H,Y)$. It is easy to see that this identification between $A$ and $\hat{A}$ does not affect membership in the $p$-Wiener algebra; precisely:  $A\in\W_p(E)$ if and only if $\hat{A}\in\W_p(\hat{E})$.
For the following sections, let us drop all the hats in $\hat{A}, \hat{E}$ and $\hat{Y}$ and assume that $A$ is an operator on $E=\ell^2(\Z^d,Y)$ for some $d\in\N$ and some Banach space $Y$ satisfying Globevnik's property.

\section{The \texorpdfstring{$\pi$}{pi} method for \texorpdfstring{$G=\Z^d$}{G=Zd}: two-sided truncations with one periodisation} \label{sec:pi_Zd}

The $\pi$ method for a given operator consists of a two-sided truncation with a one-sided periodisation.
So let $A$ be an operator on $E=\ell^2(\Z^d,Y)$ with $d\in\N$ and a Hilbert space $Y$.
Fix a window size $n\in\N$ and let
\[
W :=W_n:= \{1,\dots,n\}^d\subset\Z^d
\]
be the finite window that we use to form the local patches of our operator $A$. We will suppress the parameter $n$ for the following subsections.

\subsection{Partitions of \texorpdfstring{$\Z^d$}{Zd}, periodised truncations and operator \texorpdfstring{$\pi$}{pi} patches \texorpdfstring{$A_k$}{Ak}}

For $k\in \Z^d$, let $P_{k}\in L(E)$ be the truncation operator corresponding to the shifted window $k+W$; that is, the operator of multiplication by the characteristic function of the set $k+W$: for $x\in E$ we have
\[
(P_kx)_i = \begin{cases}
                x_i & i\in k+W,\\
                0& i\notin k+W,
             \end{cases}
             \qquad i\in\Z^d.
\]
Fixing our $k\in\Z^d$, we think of $\Z^d$ as partitioned into shifted copies $s+W$ of $W$ with the offset $s$ running through $k+n\mathbb Z^d$. Then the particular cubes $s+W$ with $s=k+nv$ for $v\in\{-1,0,1\}^d$ are the cube of our current focus, $k+W$, and its adjacent cubes.

And now let $\hat P_{k}\in L(E)$ be the periodised truncation operator corresponding to the shifted window $k+W$. In $d=1$, abbreviating $x|_{s+W}=:\bfx_s$ for $s\in\Z^d=\Z$, the idea is to have
\[
\hat P_k:\ (\dots,\bfx_{k-n},\framebox{$\bfx_k$},\bfx_{k+n},\dots)\ \mapsto\ (\dots,0,\framebox{$\bfy$},0,\dots)\quad\text{with}\quad \bfy=\bfx_{k-n}+\bfx_k+\bfx_{k+n},
\]
where the framed box represents the cube of current focus, $k+W$.
The general case $d\in\N$ is then
\begin{equation*} \label{eq:Pkhat}
 \hat P_k := P_k\sum_{v\in\{-1,0,1\}^d}V_{nv} = P_k\left(I+\sum_{v\in\mathbb Z^d, |v|_\infty=1}V_{nv}\right).
\end{equation*}
So for $x\in E$, its periodised truncation $\hat P_kx$ is supported at $k+W$ only, where it is the sum of the restriction of $x$ to all the cubes $k+nv+W$ with $v\in\{-1,0,1\}^d$
after shifting them to the current cube, $k+W$.

As with the $V_j$'s, we may also use the symbols $P_k$ and $\hat P_k$ for the corresponding truncations on $\ell^2(\Z^d)$, i.e.\ for $Y=\C$.

While, by definition, $\hat P_k$ collects and adds information from a certain neighborhood of $k+W$, its adjoint $\hat P_k^*$ takes information from the current cube $k+W$ and copies it to all adjacent cubes. For illustration in $d=1$, again abbreviating $x|_{s+W}=:\bfx_s$ for $s\in\Z^d=\Z$, we have
\[
\hat P_k^*:\ (\dots,\bfx_{k-n},\framebox{$\bfx_k$},\bfx_{k+n},\dots)\ \mapsto\ (\dots,0,\bfx_k,\framebox{$\bfx_k$},\bfx_k,0,\dots),
\]
where the framed box represents the cube $k+W$.
The case of general $d\in\N$ in formulas:
\begin{equation} \label{eq:Pkhat*}
(\hat P_k^*x)_i\ =\ \left\{\begin {array}{cl}x_{i\searrow k+W}&\text{if }\dist_\infty(i,k+W)\le n,\\0&\text{otherwise,}
\end{array}\right.\qquad\qquad i\in\Z^d,
\end{equation}
where, for $i\in\Z^d$, we write $i\searrow k+W$ for the unique element $i'\in k+W$ that has $i-i'\in n\Z^d$, meaning that $\{i'\}=(k+W)\cap(i+n\Z^d)$. Note that, clearly,
\begin{equation} \label{eq:+-k}
(i+k)\searrow k+W\ =\ (i\searrow W)+k.
\end{equation}

\begin{lemma} \label{lem:Pkhat}
Let $k\in\Z^d$. Then we have
\[
\hat P_kP_k=P_k,\quad P_k\hat P_k=\hat P_k,\quad \hat P_k^2=\hat P_k
\]
and
\[
P_k\hat P_k^*=P_k,\quad \hat P_k^* P_k=\hat P_k^*,\quad (\hat P_k^*)^2=\hat P_k^*.
\]
\end{lemma}
\begin{proof}
Firstly, $\hat P_kP_k=P_k(I+\sum_{v\in\mathbb Z^d, |v|_\infty=1}V_{nv})P_k=P_kIP_k=P_k$ since $P_kV_uP_k=0$ if $|u|_\infty\ge n$.
Secondly, abbreviating $\sum_{v\in\{-1,0,1\}^d}V_{nv}=:S$, we have $P_k\hat P_k=P_kP_kS=P_kS=\hat P_k$ since $P_k^2=P_k$. And finally, $\hat P_k^2=\hat P_kP_kS=P_kS=\hat P_k$ since $\hat P_kP_k=P_k$. The second line of statements follows by passing to adjoints in the first line, noting that $P_k^*=P_k$.
\end{proof}

Then, for $A\in L(E)$, the operator $P_kA\hat P_k^*$ is the $k$th $\pi$ patch of $A$ with periodisation on the input (from the matrix perspective: row-wise periodisation) and the operator $\hat P_kAP_k$ is the $k$th $\pi$ patch of $A$ with periodisation on the output (from the matrix perspective: column-wise periodisation).

\subsection{The vector patches \texorpdfstring{$\tilde x_k$}{tilde xk} of \texorpdfstring{$x\in E$}{x in E}: soft truncation and weights}

Let $x\in E$ and $k\in G$. Let $w\in \ell^2(\Z^d)$ with $w\neq 0$ and $\supp w \subseteq W$ a \emph{weight}. We define the \emph{vector patch} $\tilde x_k$ from $x$ with respect to the weight $w$ by
\begin{equation}
\label{eq:patchx}
\tilde{x}_k:=M_{V_k w}x,
\end{equation}
so that $(\tilde x_k)_i = w_{i-k}\cdot x_i$ for all $i\in\Z^d$, i.e.\ $(\tilde x_k)_{k+m} = w_m\cdot x_{k+m}$ for all $m\in\Z^d$.

\begin{remark}
    The introduction of the weight $w$ yields an additional parameter which can be used to optimise error terms later on. One possible choice for $w$ is the characteristic function of $W$.
    However, there may be better choices of $w$.
\end{remark}

\begin{lemma}
 \label{lem:lem-trick1}
 Let $x\in E$. Then
 \[\sum_{k\in \Z^d} \|\tilde x_k\|^2 = \|x\|_2^2\,\|w\|_2^2.\]
\end{lemma}

\begin{proof}
We compute
\[
\sum_{k\in \Z^d} \|\tilde x_k\|^2\, =\, \sum_{k\in \Z^d}\|M_{V_kw}x\|^2\, =\, \sum_{k\in \Z^d}\sum_{i\in \Z^d}\|w_{i-k}x_i\|^2\, =\, \sum_{i\in \Z^d}\|x_i\|^2\sum_{k\in \Z^d}|w_{i-k}|^2\, =\, \|x\|_2^2\,\|w\|_2^2,
\]
where we use that $\Z^d$ is a group.
\end{proof}

\subsection{The row-wise \texorpdfstring{$\pi$}{pi} method with weight-dependent truncation penalty}

Here we study the $\pi$ method with row-wise periodisation; that is, for $A\in L(E)$ and $k\in \Z^d$ we consider
\begin{equation} \label{eq:patchAk_pi-row}
A_k := A_k^{({\rm row})} := P_kA\hat P_k^*,
\end{equation}
understood as acting from $\im P_k=\ell^2(k+W,Y)$ to $\im P_k=\ell^2(k+W,Y)$.

Let $B_\infty[U,n]:=\{i\in \Z^d:\; \dist_\infty(i,U)\leq n\}$ denote the ball of radius $n\in\N$ around $U\subseteq \Z^d$, and $\1_S$ the characteristic function of a set $S\subseteq \Z^d$.

\begin{theorem} \label{prop:pi-row}
Let $A\in \W_1(E)$ and $0\neq w\in \ell^2(\Z^d)$ with $\supp w\subseteq W$.
Then, for every nonzero $x\in E$, there exists a $k\in \Z^d$ such that $\tilde x_k\ne 0$ and
\begin{equation} \label{eq:patchAx_pi}
\frac{\|A_{k}\, \tilde x_{k}\|}{\| \tilde x_{k}\|}\ \le\ \frac{\|Ax\|}{\|x\|}\ +\ \eps(w,A),
\end{equation}
where
\begin{equation}\label{eq:pen_pi}
\eps(w,A) := \sum_{j\in \Z^d} \|b^{(j)}\|_\infty \sqrt{\frac{\|P_jP_0(V_j-I)w\|_2^2}{\|w\|_2^2} + \! \sum_{m\in W\setminus (j+W)} \! \frac{( \1_{B_\infty[W,n]}(m-j) |w_{(m-j)\searrow W}|+|w_{m}|)^2}{\|w\|_2^2}}
\end{equation}
and where the patches $A_k$ and $\tilde x_k$ are defined by \eqref{eq:patchAk_pi-row} and \eqref{eq:patchx} above.
\end{theorem}

Looking at the square root term on the righthand side of \eqref{eq:pen_pi},
the first term is zero if $\|j\|_\infty>n$, since then $W\cap (j+W)= \varnothing$ which means $P_jP_0=0$. So, this first term can only be nonzero for small $j$. For the second term, for $\|j\|_\infty>2n$ the characteristic function appearing there yields zero.

\begin{proof}
Take a nonzero $x\in E$ and recall the commutator notation $[B,C]:=BC-CB$. We have, for every $k\in \Z^d$,
\begin{align*}
A_k\tilde x_k &= {P_k}A\hat P_k^*M_{V_kw}x = {P_k}{\hat P_k^*}M_{V_kw}Ax\ +\ {P_k}[A,{\hat P_k^*}M_{V_kw}]x\\
&= {P_k}M_{V_kw}Ax + {P_k}[A,{\hat P_k^*}M_{V_kw}]x
 = M_{V_kw}Ax  + \sum_{j\in \Z^d} {P_k}[M_{b^{(j)}}V_j,{\hat P_k^*}M_{V_kw}]x
\end{align*}
by Lemma \ref{lem:Pkhat}, so that
\[
\|A_k\tilde x_k\| \le \|M_{V_kw}Ax\|\ +\ \sum_{j\in \Z^d} \|{P_k}[M_{b^{(j)}}V_j,{\hat P_k^*}M_{V_kw}]x\|.
\]
Applying squares, summation $\sum_{k\in \Z^d}$, a square root, and Minkowski's inequality, it follows that
\begin{align}
\sqrt{\sum_{k\in \Z^d} \|A_k\tilde x_k\|^2} &\le
 \sqrt{\sum_{k\in \Z^d}\|M_{V_kw}Ax\|^2} + \sum_{j\in \Z^d}\sqrt{\sum_{k\in \Z^d}\|{P_k}[M_{b^{(j)}}V_j,{\hat P_k^*}M_{V_kw}]x\|^2} \label{eq:tag1''}.
\end{align}
Now we evaluate the righthand side of \eqref{eq:tag1''} one by one: First, by Lemma \ref{lem:lem-trick1}, we observe
\begin{equation}\label{eq:trick1}
\sqrt{\sum_{k\in \Z^d}\|M_{V_kw}Ax\|^2} =\sqrt{\sum_{k\in\Z^d} \|(\widetilde{Ax})_k\|^2} = \sqrt{\|w\|_2^2\|Ax\|^2} = \|w\|_2 \|Ax\|.
\end{equation}
Then we bound $\|{P_k}[M_{b^{(j)}}V_j,{\hat P_k^*}M_{V_kw}]x\|^2$ for $j\in \Z^d$ and $k\in \Z^d$. Then, with Lemma \ref{lem:Pkhat},
\begin{align*}
 &\|{P_k}[M_{b^{(j)}}V_j,{\hat P_k^*}M_{V_kw}]x\|^2 \\
 & = \|P_kM_{b^{(j)}}V_j{\hat P_k^*}M_{V_kw}x - \underbrace{P_k{\hat P_k^*}}_{=P_k}M_{V_kw}M_{b^{(j)}}V_jx  \|^2\\
   &= \|P_k(M_{b^{(j)}}V_j{\hat P_k^*}M_{V_kw}x - M_{V_kw}M_{b^{(j)}}V_jx)  \|^2\\
  &= \sum_{i\in {k+W}}\|(M_{b^{(j)}}V_j{\hat P_k^*}M_{V_kw}x)_i-(M_{V_kw}M_{b^{(j)}}V_jx)_i\|^2\\
&= \sum_{i\in {k+W}}\|b^{(j)}_i\cdot  \1_{B_\infty[k+W,n]}(i-j) w_{((i-j){\searrow k+W})-k}\cdot x_{(i-j){\searrow k+W}} -w_{i-k}\cdot b^{(j)}_i\cdot x_{i-j}\|^2\quad\text{by }\eqref{eq:Pkhat*}\\
&\le \|b^{(j)}\|_\infty^2\sum_{i\in {k+W}} \|\1_{B_\infty[W,n]}(i-j-k) w_{(i-j-k){\searrow W}}\cdot x_{(i-j){\searrow k+W}}-w_{i-k}\cdot  x_{i-j}\|^2\quad\text{by }\eqref{eq:+-k}\\
&=\|b^{(j)}\|_\infty^2\sum_{m\in {W}} \|\1_{B_\infty[W,n]}(m-j) w_{(m-j){\searrow W}}\cdot x_{(m+k-j){\searrow k+W}}-w_{m}\cdot x_{m+k-j}\|^2\quad\text{with }m:=i-k\\
&=\|b^{(j)}\|_\infty^2\sum_{m\in {W}} \|\1_{B_\infty[W,n]}(m-j) w_{(m-j){\searrow W}}\cdot x_{((m-j){\searrow W})+k}-w_{m}\cdot x_{m+k-j}\|^2\quad\text{by \eqref{eq:+-k} again.}
\end{align*}
Noting that $m-j\in W$ if and only if $m\in j+W$, let us now split the last sum into a ``volume term'' $v_{k,j}$ coming from the ``volume'' $W\cap (j+W)$ and a ``boundary term'' $b_{k,j}$ coming from the ``boundary'' $W\setminus (j+W)$:
\[
\sum_{m\in W}\|\dots\|^2 = \underbrace{\sum_{m\in W\cap(j+W)}\|\dots\|^2}_{=:\ v_{k,j}} + \underbrace{\sum_{m\in W\setminus(j+W)}\|\dots\|^2}_{=:\ b_{k,j}}
\]
Clearly, in the volume term $v_{k,j}$ we can replace $(m-j){\searrow W}$ by $m-j$ and $\1_{B_\infty[W,n]}(m-j) = 1$ for all $m\in W\cap(j+W)$.

It is now time to sum up over $k\in \Z^d$:
\begin{equation} \label{eq:sumk_v+b}
\sum_{k\in \Z^d} \|{P_k}[M_{b^{(j)}}V_j,{\hat P_k^*}M_{V_kw}]x\|^2\ \le\ \|b^{(j)}\|_\infty^2\ \sum_{k\in\Z^d}(v_{k,j}+b_{k,j})
\end{equation}
For the sum of the volume terms $v_{k,j}$ we have
\begin{align}
\sum_{k\in\Z^d} v_{k,j} &= \sum_{k\in \Z^d}\sum_{m\in {W}{{\cap (j+W)}}} |w_{m-j}-w_{m}|^2 \|x_{m+k-j}\|^2\nonumber\\
&=\sum_{m\in {W}{{\cap (j+W)}}} |w_{m-j}-w_{m}|^2\sum_{k\in \Z^d} \|x_{m+k-j}\|^2\nonumber\\
&= \|{P_j}P_0(V_j-I)w\|_2^2\,\|x\|_2^2. \label{eq:v-bound}
\end{align}
The sum of the boundary terms $b_{k,j}$ needs some more attention. We make use of another Minkowski inequality (M):
\begin{align}
\sum_{k\in\Z^d} b_{k,j} &= \sum_{k\in \Z^d} \sum_{m\in {W\setminus (j+W)}} \|\1_{B_\infty[W,n]}(m-j)w_{(m-j){\searrow W}}\cdot x_{((m-j){\searrow W})+k}-w_{m}\cdot x_{m+k-j}\|^2\nonumber\\
&\le \sum_{k\in \Z^d} \sum_{m\in {W}{{\setminus (j+W)}}}\big( \1_{B_\infty[W,n]}(m-j) |w_{(m-j){\searrow W}}|\cdot \|x_{((m-j){\searrow W})+k}\|+|w_{m}|\cdot \|x_{m+k-j}\|\big)^2\nonumber\\
&= \sum_{m\in {W}{{\setminus (j+W)}}} \sum_{k\in \Z^d} \big( \1_{B_\infty[W,n]}(m-j) |w_{(m-j){\searrow W}}|\cdot \|x_{((m-j){\searrow W})+k}\|+|w_{m}|\cdot \|x_{m+k-j}\|\big)^2\nonumber\\
&\stackrel{\text{(M)}}\le \sum_{m\in {W}{{\setminus (j+W)}}} \Bigg( \1_{B_\infty[W,n]}(m-j) |w_{(m-j){\searrow W}}|\cdot \sqrt{\sum_{k\in \Z^d}\|x_{((m-j){\searrow W})+k}\|^2}\nonumber\\
&\rule{85mm}{0pt}+|w_{m}|\cdot \sqrt{\sum_{k\in \Z^d}\|x_{m+k-j}\|^2}\Bigg)^2\nonumber\\
  &=  \sum_{m\in {W}{{\setminus (j+W)}}} \left( \1_{B_\infty[W,n]}(m-j) |w_{(m-j){\searrow W}}|\cdot \|x\|_2+|w_{m}|\cdot \|x\|_2\right)^2\nonumber\\
    &=  \sum_{m\in {W}{{\setminus (j+W)}}} \big( \1_{B_\infty[W,n]}(m-j) |w_{(m-j){\searrow W}}|+|w_{m}| \big)^2\,\|x\|_2^2. \label{eq:b-bound}
\end{align}
From \eqref{eq:tag1''} and the bounds on its right-hand side via \eqref{eq:trick1}, \eqref{eq:sumk_v+b}, \eqref{eq:v-bound} and \eqref{eq:b-bound}, we derive a bound on $\sqrt{\sum_{k\in \Z^d} \|A_k\tilde x_k\|^2}$. Now, we can factor out $\|w\|_2\,\|x\|_2$ on the right-hand side. We then obtain
\begin{align}
\sqrt{\sum_{k\in \Z^d}\|A_k\tilde x_k\|^2} &\le c\|w\|_2\,\|x\|,\label{eq:tag2}
\end{align}
where
\[
c := \frac{\|Ax\|}{\|x\|} + \sum_{j\in \Z^d} \|b^{(j)}\|_\infty \sqrt{\frac{\|P_jP_0(V_j-I)w\|_2^2}{\|w\|_2^2} + \!\!\!\! \sum_{m\in W\setminus (j+W)}\!\!\!\!\!\! \frac{( \1_{B_\infty[W,n]}(m-j) |w_{(m-j)\searrow W}|+|w_{m}|)^2}{\|w\|_2^2}}.
\]
By Lemma \ref{lem:lem-trick1} again,
\[
\sum_{k\in \Z^d}\|\tilde x_k\|^2 = \sum_{k\in \Z^d}\|M_{V_kw}x\|^2 = \|w\|_2^2\,\|x\|^2,
\]
so that \eqref{eq:tag2} turns into
\[
\sqrt{\sum_{k\in \Z^d}\|A_k\tilde x_k\|^2} \le c \cdot\sqrt{\sum_{k\in \Z^d}\|\tilde x_k\|^2}
\qquad\text{and hence}\qquad
\sum_{k\in \Z^d}\|A_k\tilde x_k\|^2 \le c^2\sum_{k\in \Z^d}\|\tilde x_k\|^2.
\]
We conclude that, with $c$ as defined after \eqref{eq:tag2}, either i) $\|A_k\tilde x_k\|^2\le c^2\|\tilde x_k\|^2$ for all $k\in \Z^d$, where $\tilde x_k\ne 0$ for at least one of them or ii) $\|A_k\tilde x_k\|^2> c^2\|\tilde x_k\|^2$ for some $k$ but $\|A_k\tilde x_k\|^2< c^2\|\tilde x_k\|^2$ for others. Also then $\tilde x_k\ne 0$ for the latter. It remains to take the square root and divide by $\|\tilde x_k\|$.
\end{proof}

\subsection{Minimising the truncation penalty by variation of the weight function \texorpdfstring{$w$}{w}}

We start with an elementary lemma.

\begin{lemma}
\label{lem:P_kV_j}
Let $j,k\in \Z^d$. Then $P_kP_j = P_jP_k$ and $P_kV_j = V_{j}P_{k-j}$.
\end{lemma}

\begin{theorem}
\label{thm:upperbound}
Let $p\in [0,1]$ and $A\in \W_p(E)$.
Let $(b,c)$ be the graph over $\Z^d$ given by
\begin{align*}
    b(k,\ell) & := b^W(k,\ell) := 2\beta_{k-\ell}^p\1_{\Z^d\setminus\{0\}}(k-\ell)\1_{W}(k)\1_{W}(\ell) \quad(k,\ell\in \Z^d),\\
    c(k) & := c^W(k)  := \Bigl(\sum_{\ell\in W} \sum_{\sigma\in \{-1,0,1\}^d, |\sigma|_\infty=1} 2 \beta_{k-\ell+n\sigma}^p \Bigr) + \Bigl( \sum_{\ell\in\Z^d\setminus W} 2 \beta_{k-\ell}^p\Bigr)  \quad (k\in\Z^d),
\end{align*}
where
\[\beta_j:=\Bigl(\frac{\|b^{(j)}\|_\infty + \|b^{(-j)}\|_\infty}{2}\Bigr), \quad j\in\Z^d.\]
Then
\begin{align}
\inf_{\begin{array}{c}{\scriptstyle w\in\ell^2(\Z^d)\setminus\{0\},}\\{\scriptstyle \supp w\subseteq W}\end{array}}\varepsilon(w,A)
& \leq \sqrt{\sum_{j\in \Z^d\setminus\{0\}} \Bigl(\frac{\|b^{(j)}\|_\infty + \|b^{(-j)}\|_\infty}{2}\Bigr)^{2-p}} \sqrt{\min \Spec L_W^{(D)}}
\label{eq:Weps}
=: \eps_p(W,A),
\end{align}
where $L_W^{(D)}$ is the Dirichlet Laplacian with respect to $W$ for $(b,c)$.
\end{theorem}

Note that $\eps_p(W,A)$ only depends on $W$ and not on $w$ anymore.

\begin{proof}
For $j\in \Z^d$ let $B_j:=P_jP_0(V_j-I)P_0\colon \ell^2(W)\to \ell^2(\Z^d) $ and for $j,m\in \Z^d$ let $T_{j,m}\colon \ell^2(W)\to \mathbb{C}^2$ by $T_{j,m}w:=\begin{pmatrix} \1_{B_\infty[W,n]}(m-j)w_{(m-j)\searrow W}\\w_m\end{pmatrix}$.
By Lemma \ref{lem:P_kV_j} and the fact that the $P_k$ are projections, for all $j\in\Z^d$ we observe $B_{-j} = -V_{-j}B_j$, hence $\|B_{-j}w\| = \|B_jw\|$ since $V_{-j}$ is an isometry.
Moreover, for $j\in\Z^d$ we observe
$\sum_{m\in W\setminus (j+W)} \|T_{j,m}w\|^2 = \sum_{m\in W\setminus (-j+W)} \|T_{-j,m}w\|^2$.

Set $B:=\sum_{j\in \Z^d} \beta_j^p B_j^HB_j$ and $T:=\sum_{j\in \Z^d} \beta_j^p \sum_{m\in W\setminus (j+W)} T_{j,m}^HT_{j,m}$.
Then, using the estimate $\|T_{j,m}w\|_1 \leq \sqrt{2}\|T_{j,m}w\|_2$, we obtain
\begin{align*}
    \eps(w,A) & = \sum_{j\in \Z^d} \|b^{(j)}\|_\infty \sqrt{\frac{\|P_jP_0(V_j-I)w\|_2^2}{\|w\|_2^2} + \sum_{m\in W\setminus (j+W)} \frac{\|T_{j,m}w\|_1^2}{\|w\|_2^2}} \\
    & \leq \sum_{j\in \Z^d\setminus\{0\}} \beta_j^{1-p/2+p/2} \sqrt{\frac{\|B_jw\|_2^2}{\|w\|_2^2} + 2\sum_{m\in W\setminus (j+W)} \frac{\|T_{j,m}w\|_2^2}{\|w\|_2^2}}.
\end{align*}
After an application of the Cauchy--Schwarz inequality, we obtain
\begin{align*}
    \varepsilon(w,A) & \leq \sqrt{\sum_{j\in \Z^d\setminus\{0\}} \|b^{(j)}\|_\infty^{2-p}} \sqrt{\sum_{j\in\Z^d\setminus\{0\}} \beta_j^p \frac{\|B_jw\|_2^2}{\|w\|_2^2} + 2\sum_{j\in\Z^d\setminus\{0\}} \beta_j^p \sum_{m\in W\setminus (j+W)} \frac{\|T_{j,m} w\|_2^2}{\|w\|_2^2}} \\
    & = \sqrt{\sum_{j\in \Z^d\setminus\{0\}} \|b^{(j)}\|_\infty^{2-p}} \sqrt{\frac{\langle (B+2T)w,w\rangle}{\|w\|_2^2}}.
\end{align*}
Note that, by construction, $B+2T$ is selfadjoint and non-negative (in the spectral sense). We can thus estimate
\begin{align*}
\inf_{\begin{array}{c}{\scriptstyle w\in\ell^2(\Z^d)\setminus\{0\},}\\{\scriptstyle \supp w\subseteq W}\end{array}} \varepsilon(w,A) &\leq \sqrt{\sum_{j\in \Z^d\setminus\{0\}} \|b^{(j)}\|_\infty^{p-2}} \sqrt{\inf_{\begin{array}{c}{\scriptstyle w\in\ell^2(\Z^d)\setminus\{0\},}\\{\scriptstyle \supp w\subseteq W}\end{array}} \frac{\langle (B+2T)w,w\rangle}{\|w\|_2^2}}\\
&= \sqrt{\sum_{j\in \Z^d\setminus\{0\}} \|b^{(j)}\|_\infty^{2-p}} \sqrt{\min \Spec (B+2T)}.
\end{align*}
It remains to show that $B+2T = L_W^{(D)}$.

For $f,g\in \ell^2(\Z^d)$ we calculate
\begin{align*}
    \langle Bf, g\rangle & = \sum_{j\in\Z^d\setminus\{0\}} \beta_j^p \langle B_j f, B_j g\rangle\\
    & = \sum_{j\in\Z^d} \1_{\Z^d\setminus\{0\}}(j) \beta_j^p \sum_{k\in\Z^d} (f_{k-j}-f_k)\1_{W}(k)\1_{W}(k-j) (\overline{g_{k-j}-g_{k}})\1_{W}(k)\1_{W}(k-j)\\
    & \stackrel{\ell=k-j}{=} \sum_{k\in\Z^d} \sum_{\ell\in\Z^d} \beta_{k-\ell}^p\1_{\Z^d\setminus\{0\}}(k-\ell)\1_{W}(k)\1_{W}(\ell) (f_{k}-f_{\ell})(\overline{g_{k}-g_{k-\ell}}) \\
    & = \frac{1}{2}\sum_{k,\ell\in \Z^d} b(k,\ell)(f_{k}-f_{\ell})(\overline{g_{k}-g_{k-\ell}}).
\end{align*}
Moreover,
\begin{align*}
    \langle 2Tf, g\rangle & = 2 \sum_{j\in\Z^d\setminus\{0\}} \beta_j^p \sum_{k\in W\setminus(j+W)} \bigl( \1_{B_\infty[W,n]}(k-j)f_{(k-j)\searrow W} \overline{g_{(k-j)\searrow W}} + f_k \overline{g_k}\bigr) \\
    & = 2 \sum_{j\in\Z^d\setminus\{0\}} \beta_j^p \sum_{k\in \Z^d} \1_{W}(k) \1_{W^c}(k-j)\bigl( \1_{B_\infty[W,n]}(k-j)f_{(k-j)\searrow W} \overline{g_{(k-j)\searrow W}} + f_k \overline{g_k}\bigr) \\
    & \stackrel{\ell:=k-j}{=} \sum_{k\in \Z^d} \sum_{\ell\in\Z^d\setminus\{k\}} 2 \beta_{k-\ell}^p  \1_{W}(k) \1_{W^c}(\ell)\bigl( \1_{B_\infty[W,n]}(\ell)f_{\ell\searrow W} \overline{g_{\ell\searrow W}} + f_k \overline{g_k}\bigr).
\end{align*}
For $\ell\in \Z^d$ write $\ell':= \ell\searrow W \in W$. Then
\begin{align*}
    \langle 2Tf, g\rangle
    & = \sum_{k\in W} \sum_{\ell\in B_\infty[W,n]\setminus W} 2 \beta_{k-\ell}^p f_{\ell'} \overline{g_{\ell'}} + \sum_{k\in W} \Bigl(\sum_{\ell\in\Z^d\setminus W} 2 \beta_{k-\ell}^p\Bigr) f_k \overline{g_k} \\
    & \stackrel{m:=\ell'}{=} \sum_{k\in W} \sum_{m\in W}\sum_{\sigma\in \{-1,0,1\}^d, |\sigma|_\infty=1} 2 \beta_{k-(m+n\sigma)}^p f_{m} \overline{g_{m}} + \sum_{k\in W} \Bigl( \sum_{\ell\in\Z^d\setminus W} 2 \beta_{k-\ell}^p\Bigr) f_k \overline{g_k} \\
    & = \sum_{k\in W} \Bigl(\sum_{m\in W} \sum_{\sigma\in \{-1,0,1\}^d, |\sigma|_\infty=1} 2 \beta_{k-m+n\sigma}^p \Bigr) f_{k} \overline{g_{k}} + \sum_{k\in W} \Bigl( \sum_{\ell\in\Z^d\setminus W} 2 \beta_{k-\ell}^p\Bigr) f_k \overline{g_k},
\end{align*}
where in the last step we switched notation between $k$ and $m$ and made use of the symmetry of the $\beta_j$'s as well as the set of $\sigma$'s we sum over.
We thus conclude
\begin{align*}
    \langle 2Tf, g\rangle
    & = \sum_{k\in W} \left(\Bigl(\sum_{\ell\in W} \sum_{\sigma\in \{-1,0,1\}^d, |\sigma|_\infty=1} 2 \beta_{k-\ell+n\sigma}^p \Bigr) + \Bigl( \sum_{\ell\in\Z^d\setminus W} 2 \beta_{k-\ell}^p\Bigr) \right) f_k \overline{g_k} \\
    & = \sum_{k\in W} c(k) f_k \overline{g_k}.
\end{align*}
Hence, $B+2T = L_ W^{(D)}$.
\end{proof}

\begin{remark}
    In \cite{CW.ML.CS:locpseugroups}, see also \cite{CW.Heng.ML:JST}, for two other truncation methods, the $\tau_1$ and the $\tau$ method, it was shown that $\eps_p(W,A)\to 0$ as $n\to \infty$ (note that $W=\{1,\ldots,n\}^d$).
    In view of Theorem \ref{thm:upperbound}, as $n\to \infty$, we observe that $b^W\to b$ and $c^W\to c$ pointwise for $b$ and $c$ given by
    \begin{align*}
        b(k,\ell) & = 2\beta_{k-\ell}^p\1_{\Z^d\setminus\{0\}}(k-\ell) ,\\
        c(k) & = \sum_{\ell\in \Z^d} \sum_{\sigma\in \{-1,0,1\}^d, |\sigma|_\infty=1} 2 \beta_{k-\ell+n\sigma}^p \\
        & = \sum_{\sigma\in \{-1,0,1\}^d, |\sigma|_\infty=1} \sum_{\ell\in \Z^d}  2 \beta_{k-\ell+n\sigma}^p = 2(3^d-1)\|(\beta_j)_j\|_p^p
    \end{align*}
    for $k,\ell\in\Z^d$, so $c$ is a constant (and positive as soon as $A\neq 0$). By \cite[Lemma 1.21]{KellerLenzWojciechowskiBook}, we observe $L_W^{(D)} \to L_{b,c}$ in strong resolvent sense. Note that $L_{b,c} = L_{b,0} + c$, and $L_{b,0}$ is non-negative and $c$ is positive for $A\neq 0$. The argument in \cite{CW.ML.CS:locpseugroups} to show that $\eps_p(W,A)\to 0$ for the $\tau_1$ and the $\tau$ method rested on $\min \Spec L_W^{(D)}\to \min\Spec L_{b,c} = 0$ as $n\to \infty$ as a consequence of the strong resolvent convergence and semicontinuity of the spectrum. However, in case of the $\pi$ method, we observe $\min\Spec L_{b,c} >0$ (for $A\neq 0$), so we cannot assure that $\eps_p(W,A)\to 0$ as $n\to \infty$.
\end{remark}

\subsection{Bounds on the lower norm and the pseudospectrum} \label{sec:bounds_pi}

For $A\in L(E)$ and $k\in\Z^d$ we set
\begin{equation*}
A_k^{({\rm row})} := P_kA\hat P_k^*
\quad\text{and}\quad
A_k^{({\rm col})} := \hat P_k A P_k
\end{equation*}
for the row-wise and the column-wise periodised truncations of $A$.

Theorem \ref{prop:pi-row} gives rise to a lower bound for the lower norm $\nu(A)$ of $A\in \W_1(E)$.

\begin{corollary}[\bf Lower bound on the lower norm] \label{cor:nu_pi}
Let $A\in\W_1(E)$ and $0\neq w\in \ell^2(\Z^d)$ with $\supp w\subseteq W$.
Then
\[
\inf_{k\in G}\nu(A_k^{({\rm row})}) \le \nu(A) + \eps(w,A).\]
Moreover, for $p\in[0,1]$ and $A\in\W_p(E)$ we have
\[\inf_{k\in G}\nu(A_k^{({\rm row})}) \le \nu(A) + \eps_p(W,A).
\]
\end{corollary}

\begin{proof}
For all $x\in \ell^2(\Z^d)\setminus\{0\}$ and the corresponding $k\in \Z^d$ in \eqref{eq:patchAx_pi}, we have
\[
\nu(A_k^{({\rm row})}) \le \frac{\|A_{k}^{({\rm row})}\, \tilde x_{k}\|}{\| \tilde x_{k}\|} \le \frac{\|Ax\|}{\|x\|} + \eps(w,A).
\]
By passing to $\inf_{k\in \Z^d}$ and to $\inf_{x\in \ell^2(\Z^d)\setminus\{0\}}$, we conclude the first inequality. The second inequality follows by passing to  $\inf_{w\ne 0, \supp w\subseteq W}$ in the first, followed by application of \eqref{eq:Weps}.
\end{proof}

In order to obtain information on the spectra and pseudospectra of $A\in L(E)$, we need an estimate of $\mu(A)$, so additionally to Corollary \ref{cor:nu_pi} we need a corresponding estimate for $\nu(A^*)$.
However, other than for the $\tau$-method in \cite{CW.Heng.ML:JST,CW.ML.CS:locpseugroups}, a patch of the adjoint is not the adjoint of the patch, $(A^*)_k\ne(A_k)^*$, whence we are not getting rid this time of the adjoints in the formulas of the pseudospectral bounds. Having said that, this equality however does hold if we switch between row-wise and column-wise $\pi$ patches,
\begin{equation} \label{eq:patchA_pi}
A_k^{({\rm row})} := P_kA\hat P_k^*
\qquad\text{and}\qquad
A_k^{({\rm col})} := \hat P_k A P_k,
\qquad k\in\Z^d,
\end{equation}
bringing the column-wise $\pi$ method back into the picture via the row-wise patches of $A^*$. Here are the details:

\begin{lemma} \label{lem:row+col}
Let $k\in\Z^d$. Then
\[
\big(A_k^{({\rm row})}\big)^* = (A^*)_k^{({\rm col})}
\qquad\text{and}\qquad
\big(A_k^{({\rm col})}\big)^* = (A^*)_k^{({\rm row})}.
\]\end{lemma}
\begin{proof}
We check the first equality:
\[
\big(A_k^{({\rm row})}\big)^* = \big(P_k A\hat P_k^* \big)^* = \hat P_k A^*P_k^* = \hat P_k A^*P_k = (A^*)_k^{({\rm col})}
\]
since $P_k^*=P_k$. The second equality follows from the first by putting $A^*$ in place of $A$.
\end{proof}

\begin{lemma} \label{lem:finsquare}
Let $S$ be a finite set and $A\colon \ell^2(S)\to\ell^2(S)$ linear. Then $\nu(A)=\nu(A^*)=\mu(A)$.
\end{lemma}

\begin{proof}
Note that $A$ and $A^*$ are either a) both singular or b) both invertible. In case a), by standard linear algebra arguments for finite square matrices, both have a nontrivial kernel, so that $\nu(A)=0=\nu(A^*)$. In case b), $\nu(A)=\nu(A^*)>0$ by e.g. \cite[Lemma 2.10]{HagLiSei}.
\end{proof}

From Lemma \ref{lem:finsquare} and Lemma \ref{lem:row+col}, we immediately deduce:
\[
\begin{array}{ccccc}
\nu(\,(A^*)_k^{({\rm col})}\,)&=&\nu(\,\big(A_k^{({\rm row})}\big)^*\,)&=&\nu(\,A_k^{({\rm row})}\,),\\[1mm]
\nu(\,(A^*)_k^{({\rm row})}\,)&=&\nu(\,\big(A_k^{({\rm col})}\big)^*\,)&=&\nu(\,A_k^{({\rm col})}\,)
\end{array}
\]
and hence,
\begin{equation} \label{eq:row+col_AA*}
\min\big\{\,\nu(A_k^{({\rm col})}),\nu((A^*)_k^{({\rm col})})\,\big\}\ =\ \min\big\{\,\nu(A_k^{({\rm row})}),\nu((A^*)_k^{({\rm row})})\,\big\}.
\end{equation}

Apply Corollary \ref{cor:nu_pi} to $A$ and $A^*$ and take the minimum of the two window-dependent inequalities, noting that $\eps_p(W,A^*)=\eps_p(W,A)$, by \eqref{eq:Weps}. Doing so, we get
\begin{equation} \label{eq:nuAA*_pi}
\inf_{k\in G}\underbrace{\min\{\nu(A_k^{({\rm row})}),\nu((A^*)_k^{({\rm row})})\}}_{=\,\min\{\nu(A_k^{({\rm col})}),\nu((A^*)_k^{({\rm col})})\}}\ -\ \eps_p(W,A)\ \le\ \min\{\nu(A),\nu(A^*)\}\ =\ \mu(A),
\end{equation}
where the underbrace equality holds by \eqref{eq:row+col_AA*}. Apply Lemma \ref{lem:finsquare} on the level of patches, replace $A$ by $A-\lambda I$ and assume the right-hand side is $<\eps$, resp.~$\le\eps$:
\begin{corollary}[\bf Upper inclusion bounds for the pseudospectrum] \label{cor:speps_pi}
Let $p\in[0,1]$ and $A\in\W_p(E)$. Then
\[
\begin{array}{rcrl}
\speps A&\subseteq& \bigcup\limits_{k\in G} \Big(\specn_{\eps+\eps_p(W,A)} A_k^{({\rm row})}\cup\specn_{\eps+\eps_p(W,A)} (A^*)_k^{({\rm row})}\Big),&\qquad \eps>0,\\[1mm]
\speps A&\subseteq& \bigcup\limits_{k\in G} \Big(\specn_{\eps+\eps_p(W,A)} A_k^{({\rm \,col\,})}\cup\specn_{\eps+\eps_p(W,A)} (A^*)_k^{({\rm \,col\,})}\Big),&\qquad \eps>0,\\[1mm]
\Speps A& \subseteq&  \clos\bigcup\limits_{k\in G} \Big(\Specn_{\eps+\eps_p(W,A)} A_k^{({\rm row})}\cup\Specn_{\eps+\eps_p(W,A)} (A^*)_k^{({\rm row})}\Big),&\qquad \eps\ge 0\qquad\text{and}\\[1mm]
\Speps A& \subseteq&  \clos\bigcup\limits_{k\in G} \Big(\Specn_{\eps+\eps_p(W,A)} A_k^{({\rm \,col\,})}\cup\Specn_{\eps+\eps_p(W,A)} (A^*)_k^{({\rm \,col\,})}\Big),&\qquad \eps\ge 0.
\end{array}
\]
\end{corollary}
Note that
\begin{align}
\nonumber
\Big\{\lambda\in\C: \inf_{k\in G}\min\big\{\nu(A_k-\lambda I_k), &\, \nu((A^*)_k-\lambda I_k)\big\}\le\eps\Big\}\\
\label{eq:3.1_pi}
&=\ \clos\bigcup_{k\in G} \Big(\Specn_{\eps+\eps_p(W,A)} A_k\,\cup\,\Specn_{\eps+\eps_p(W,A)} (A^*)_k\Big)
\end{align}
for $A_k\in\{A_k^{({\rm row})},A_k^{({\rm col})}\}$, see \cite[Proposition 3.1]{CW.Heng.ML:JST}.

\subsection{Special case: tridiagonal operators on \texorpdfstring{$\ell^2(\Z)$}{ell2(Z)}}

The special case of a tridiagonal $A\in L(\ell^2(\Z))$ was considered in \cite{CW.Heng.ML:JST}. In the setting and notations of \cite{CW.Heng.ML:JST} we have $d=1$, $(b^{(1)},b^{(0)},b^{(-1)})=(\alpha,\beta,\gamma)$ (all the other diagonals are zero) and $W=\{1,\dots,n\}$. For the evaluation of $\eps(w,A)$ in \eqref{eq:pen_pi}, we abbreviate
\[
\begin{pmatrix}w_1-w_2\\\vdots\\w_{n-1}-w_{n} \end{pmatrix}\ =:\ \Delta w
\]
and look through $j\in \{-1,0,1\}$:
\begin{itemize}
\item $j=-1$:
\begin{itemize}[label=$\boldsymbol\cdot$]
\item ${P_j}P_0(V_j-I)P_0w=-\Delta w$,
\item $W\setminus (j+W)=\{n\}$,
\item $\sum_{m\in {W}{{\setminus (j+W)}}} (\1_{B_\infty[W,n]}(m-j) |w_{(m-j){\searrow W}}|+|w_{m}|)^2=(|w_1|+|w_n|)^2$,
\end{itemize}

\item $j=0$: $V_j-I=0$, $W\setminus (j+W)=\varnothing$,

\item $j=1$:
\begin{itemize}[label=$\boldsymbol\cdot$]
\item ${P_j}P_0(V_j-I)P_0w=\Delta w$,
\item $W\setminus (j+W)=\{1\}$,
\item $\sum_{m\in {W}{{\setminus (j+W)}}} (\1_{B_\infty[W,n]}(m-j) |w_{(m-j){\searrow W}}|+|w_{m}|)^2=(|w_n|+|w_1|)^2$.
\end{itemize}
\end{itemize}
Summarising, we get that
\begin{align*}
\eps(w,A)
&= \|b^{(-1)}\|_\infty \sqrt{ \frac{\|\Delta w\|_2^2}{\|w\|_2^2} \!+\! \frac{(|w_1|+|w_n|)^2}{\|w\|_2^2}}  + \|b^{(0)}\|_\infty\cdot 0   +  \|b^{(1)}\|_\infty \sqrt{ \frac{\|\Delta w\|_2^2}{\|w\|_2^2}\!+\!\frac{(|w_1|+|w_n|)^2}{\|w\|_2^2}}\\
&= (\|\alpha\|_\infty+\|\gamma\|_\infty)\sqrt{ \frac{\|\Delta w\|_2^2+(|w_1|+|w_n|)^2}{\|w\|_2^2}},
\end{align*}
which is exactly what (4.3) in Proposition 4.1 of \cite{CW.Heng.ML:JST} says.

\subsection{Example: The honeycomb lattice}
Looking back to equality \eqref{eq:fundthm}, every finitely generated abelian group $G$ is of the form $\Z^d\oplus H$ with some finite abelian group $H$. After the case $G=\Z^d$ has been discussed long enough and the finite case $G=H$ is not very interesting for localisation, let us look at a mixed example $G=\Z^d\oplus H$ here with $d=2$ and $H=\Z/2\Z$.

Putting $f_1=\binom{3}{\sqrt 3}$ and $f_2=\binom{0}{2\sqrt 3}\in\R^2$, the integer span \eqref{eq:span} of $f_1$ and $f_2$ is the grid shown in blue in Figure \ref{fig:honeycomb} below, $G_0:=\spn\{f_1,f_2\}\cong\Z^2$. Together with a shifted copy, $G_1:=f_3+G_0$ with $f_3=\binom{2}{0}$, the two grids form the so-called honeycomb lattice, see e.g.\ \cite[Example 3.1]{CW.ML.CS:locpseugroups}.

\begin{figure}[ht]
\centering
\begin{tikzpicture}[scale=0.51]
\clip(6.6,{0.5+0.65*1.73-0.1}) rectangle ({13.8+1.73*cos(30)},{8.3+1.73+1.73*sin(30)});
\node[
  draw=black!20!white,
  fill=black!12,
  line width=1.2pt,
  rounded corners=5pt,
  inner sep=6pt,
  fit={({10.5+1.8*cos(30)},{2.6+1.7+1.8*sin(30)}) ({11.5+1.8*cos(30)},{2.6+1.7+1.8*sin(30)})}
] (paar1) {};
\foreach \i in {0,...,6} {
  \foreach \j in {0,...,7} {
     \foreach \a in {0,120,240} \draw [black!15,line width=1pt] (3*\i,2*sin{60}*\j) -- +(\a:1);
     \foreach \a in {0,120,240} \draw [black!15,line width=1pt] (3*\i+3*cos{60},2*sin{60}*\j+sin{60}) -- +(\a:1);
  }
}
\foreach \k in {1,...,10} {
   \draw[blue,line width=0.7pt] ({3*\k-12},0) -- +({17.3*1.4},{10*1.4});
   \draw[blue,line width=0.7pt] ({1.5*\k+1.5},0) -- +(0,{9*1.4});
}
\foreach \i in {0,...,6} {
  \foreach \j in {0,...,7} {
     \draw[fill] (3*\i,2*sin{60}*\j) circle (0.1);
     \draw[fill] (3*\i+3*cos{60},2*sin{60}*\j+sin{60}) circle (0.1);
     \draw[fill] (1+3*\i,2*sin{60}*\j) circle (0.1);
     \draw[fill] (1+3*\i+3*cos{60},2*sin{60}*\j+sin{60}) circle (0.1);
  }
}
\draw[->,line width=2pt,blue] (7.5,2.6) -- +(30:1.73) node[xshift=2mm, yshift=-1.5mm] {$\mathbf{f_1}$};
\draw[->,line width=2pt,blue] (7.5,2.6) -- +(90:1.73) node[xshift=1.5mm, yshift=3mm] {$\mathbf{f_2}$};
\draw[fill,black] (7.5,2.6) circle (0.2) node[below=2mm, right] {\Large $\bf o$};
\draw[white,thick] (7.5,2.6) circle (0.1);
\end{tikzpicture}
~ ~
\begin{tikzpicture}[scale=0.51]
\clip(6.6,{0.5+0.65*1.73-0.1}) rectangle ({13.8+1.73*cos(30)},{8.3+1.73+1.73*sin(30)});
\node[
  draw=black!20!white,
  fill=black!12,
  line width=1.2pt,
  rounded corners=5pt,
  inner sep=6pt,
  fit={({10.5+1.8*cos(30)},{2.6+1.7+1.8*sin(30)}) ({11.5+1.8*cos(30)},{2.6+1.7+1.8*sin(30)})}
] (paar1) {};
\foreach \k in {1,...,10} {
   \draw[blue!30,line width=0.7pt] ({3*\k-12},0) -- +({17.3*1.4},{10*1.4});
   \draw[blue!30,line width=0.7pt] ({1.5*\k+1.5},0) -- +(0,{9*1.4});
   \draw[red,line width=0.7pt] ({3*\k-11},0) -- +({17.3*1.4},{10*1.4});
   \draw[red,line width=0.7pt] ({1.5*\k+2.5},0) -- +(0,{9*1.4});
}
\foreach \i in {0,...,6} {
  \foreach \j in {0,...,7} {
  }
}
\foreach \i in {0,...,6} {
  \foreach \j in {0,...,7} {
     \draw[fill] (3*\i,2*sin{60}*\j) circle (0.1);
     \draw[fill] (3*\i+3*cos{60},2*sin{60}*\j+sin{60}) circle (0.1);
     \draw[fill] (1+3*\i,2*sin{60}*\j) circle (0.1);
     \draw[fill] (1+3*\i+3*cos{60},2*sin{60}*\j+sin{60}) circle (0.1);
  }
}
\draw[fill,black] (7.5,2.6) circle (0.2) node[xshift=2mm,yshift=3mm] {\Large $\bf o$};
\draw[white,thick] (7.5,2.6) circle (0.1);
\draw[->,line width=2pt,red] (7.5,2.6) -- +(0:1) node[xshift=2.5mm,yshift=-1mm] {$\mathbf{f_3}$};
\end{tikzpicture}
~ ~
\begin{tikzpicture}[scale=0.51]
\clip(6.6,{0.5+0.65*1.73-0.1}) rectangle ({13.8+1.73*cos(30)},{8.3+1.73+1.73*sin(30)});
\fill[blue!10] ({7.5+1.73*cos(30)},{2.6+1.73+1.73*sin(30)}) -- ++(30:3.5) -- ++(90:3.5) -- ++(-150:3.5) -- cycle;
\fill[red!10] ({10.5+1.73*cos(30)},{0.9+1.73+1.73*sin(30)}) -- ++(30:3.5) -- ++(90:3.5) -- ++(-150:3.5) -- cycle;
\node[
  draw=black!20!white,
  fill=black!12,
  line width=1.2pt,
  rounded corners=5pt,
  inner sep=6pt,
  fit={({10.5+1.8*cos(30)},{2.6+1.7+1.8*sin(30)}) ({11.5+1.8*cos(30)},{2.6+1.7+1.8*sin(30)})}
] (paar1) {};
\node[
  draw=black!20!white,
  fill=black!12,
  line width=1.2pt,
  rounded corners=5pt,
  inner sep=6pt,
  fit={({7.5+1.8*cos(30)},{4.3+1.7+1.8*sin(30)}) ({8.5+1.8*cos(30)},{4.3+1.7+1.8*sin(30)})}
] (paar2) {};
\foreach \i in {0,...,6} {
  \foreach \j in {0,...,7} {
     \foreach \a in {0,120,240} \draw [black!30,line width=1pt] (3*\i,2*sin{60}*\j) -- +(\a:1);
     \foreach \a in {0,120,240} \draw [black!30,line width=1pt] (3*\i+3*cos{60},2*sin{60}*\j+sin{60}) -- +(\a:1);
  }
}
\foreach \k in {1,...,10} {
   \draw[blue,line width=0.7pt] ({3*\k-12},0) -- +(17.3*1.4,10*1.4);
   \draw[blue,line width=0.7pt] ({1.5*\k+1.5},0) -- +(0,13);
}
\foreach \i in {0,...,6} {
  \foreach \j in {0,...,7} {
     \draw[fill] (3*\i,2*sin{60}*\j) circle (0.1);
     \draw[fill] (3*\i+3*cos{60},2*sin{60}*\j+sin{60}) circle (0.1);
     \draw[fill] (1+3*\i,2*sin{60}*\j) circle (0.1);
     \draw[fill] (1+3*\i+3*cos{60},2*sin{60}*\j+sin{60}) circle (0.1);
  }
}
\draw[fill,black] (7.5,2.6) circle (0.2) node[below=2mm, right] {\Large $\bf o$};
\draw[white,thick] (7.5,2.6) circle (0.1);
\end{tikzpicture}
\caption{On the left we see in blue the integer grid $G_0$, generated by $(f_1,f_2)$, and in the middle
we see in light blue $G_0$ again and in red the grid $G_1$, which is $G_0$ shifted by $f_3$. Also shown on the left is the honeycomb grid, noting that the hexagonal grid lines have nothing to do with the grids $G_0$ and $G_1$ that merely locate its nodes. Highlighted in gray is the pair of nodes whose values are bundled into the vector $\hat x_{3,0}$ in \eqref{eq:pair}.
On the right we see $W$ (in $(f_1,f_2)$-coordinates and for size $n=2$) highlighted in blue and $2\binom{1}{-1}+W$ highlighted in red. The highlighted gray pair corresponding to $\hat x_{3,0}$ is moreover periodised into $W$, leading to the pair that corresponds to $\hat x_{1,2}$ since $\binom{3}{0}\searrow W=\binom{1}{2}$.
}
\label{fig:honeycomb}
\end{figure}
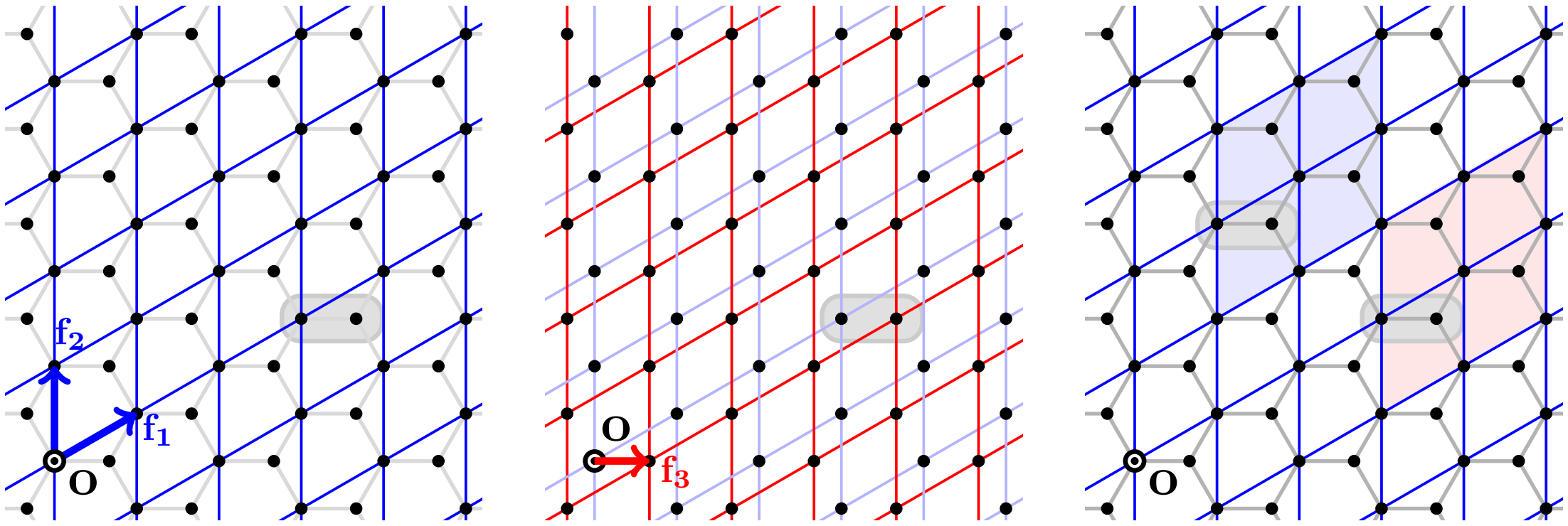

To associate a group with that honeycomb lattice, put $G:=\spn\{f_1,f_2,f_3\}$, where the group operation $+$ is that of $\R^2$ for $f_1$ and $f_2$, and it is a bit different for $f_3$, where $f_3+f_3=0$, so that $\spn\{f_3\}=\{0,f_3\}=:H$ and
\[
G=\spn\{f_1,f_2,f_3\}=\spn\{f_1,f_2\}\cup (\spn\{f_1,f_2\}+f_3)=G_0\cup G_1.
\]

For a Hilbert space $Y$, the identification \eqref{eq:l2G} will associate $x=(x_g)_{g\in G}\in\ell^2(G,Y)$ with $\hat x=(\hat x_{i,j})_{(i,j)\in\Z^2}\in \ell^2(\Z^2,\ell^2(H,Y))$, where each vector
\begin{equation} \label{eq:pair}
\hat x_{i,j} = \binom{x_{if_1+jf_2}}{x_{if_1+jf_2+f_3}}\in Y^2\cong \ell^2(H,Y), \qquad i,j\in\Z,
\end{equation}
bundles the data of $x$ from the $(i,j)$th node in $(f_1,f_2)$-coordinates, $if_1+jf_2\in G_0$, with that of its $f_3$-shifted counterpart node in $G_1$.

\bigskip

{\bf Acknowledgements.} The authors are grateful for inspiring conversations with Siegfried Beckus, Andreas Buchinger, Simon Chandler-Wilde, Matt Colbrook, Mark Embree, Paul Hege, and Mattes Wittig.

\vfill
\noindent {\bf Author's addresses:}\\[2mm]
Marko Lindner\hfill \href{mailto:lindner@tuhh.de}{\tt lindner@tuhh.de}\\
Hamburg University of Technology (TUHH)\\
Institute of Mathematics\\
Am Schwarzenberg-Campus 3\\
D-21073 Hamburg\\
Germany\\[5mm]
Christian Seifert\hfill \href{mailto:christian.seifert@tuhh.de}{\tt christian.seifert@tuhh.de}\\
Hamburg University of Technology (TUHH)\\
Institute of Mathematics\\
Am Schwarzenberg-Campus 3\\
D-21073 Hamburg\\
Germany\\
and\\
University of the Free State\\
Mathematics and Applied Mathematics \\
Bloemfontein 9300\\
Republic of South Africa

\begin{thebibliography}{99}


\bibitem{SCIshort}
{\sc J.~Ben-Artzi, A.~C.~Hansen, O.~Nevanlinna} and {\sc M.~Seidel}:
New barriers in complexity theory: On the Solvability Complexity Index and towers of algorithms,
{\it C. R. Acad. Sci. Paris, Ser. I} {\bf 353} (2015), 931--936.

\bibitem{SCI}
{\sc J.~Ben-Artzi, M.~J.~Colbrook, A.~C.~Hansen, O.~Nevanlinna} and {\sc M.~Seidel}:
Can everything be computed? - On the Solvability Complexity Index and Towers of Algorithms,
{\tt \href{https://arxiv.org/abs/1508.03280}{arXiv:1508.03280v5}} (2020).



\bibitem{BoykoKadets}
{\sc N.~Boyko} and {\sc V.~Kadets}:
Uniform $G$-convexity for vector-valued $L_p$ spaces,
{\it Serdica Math. J.} {\bf 35} (2009), 1--14.

\bibitem{BuLiWit26}
{\sc A.~Buchinger, M.~Lindner} and {\sc M.~Wittig:}
Localizing spectra and pseudospectra of a class of unbounded operators on Hilbert space,
{\tt \href{https://https://arxiv.org/abs/2611.34335}{arxiv:2611.34335}}.


\bibitem{CW.Heng.ML:JST}
{\sc S.~N.~Chandler-Wilde, R.~Chonchaiya} and {\sc M.~Lindner:}
On spectral inclusion sets and computing the spectra and pseudospectra of bounded linear operators,
{\it Journal of Spectral Theory} {\bf 14} (2024), 719--804.



\bibitem{CW.ML.CS:locpseugroups}
{\sc S.~N.~Chandler-Wilde, M.~Lindner} and {\sc C.~Seifert:}
Localisation of pseudospectra on discrete groups,
{\tt \href{https://arxiv.org/abs/2607.29354v1}{arxiv:2607.29354v1}}.



\bibitem{Cohn}
{\sc P.~Cohn}:
{\it Algebra}, vol. I,
Wiley, 1974.


\bibitem{ColHan2023}
{\sc M.~J.~Colbrook} and {\sc A.~C.~Hansen:}
The foundations of spectral computations via the
Solvability Complexity Index hierarchy,
{\it J. Eur. Math. Soc.} {\bf 25} (2023), 4639--4718

\bibitem{Matt}
{\sc M.~J.~Colbrook:}
{\it Infinite-Dimensional Spectral Computations: Foundations, Algorithms, and Modern Applications}, Cambridge University Press, 2026.

\bibitem{Globevnik74}
{\sc J.~Globevnik} and {\sc I.~Vidav}:
On operator-valued analytic functions with constant norm,
\textit{J. Funct. Anal.}
{\bf 15} (1974), 394–403.

\bibitem{Globevnik76}
{\sc J.~Globevnik}:
Norm-constant analytic functions and equivalent norms,
\textit{Illinois J. Math.}
{\bf 20} (1976), 503--506.


\bibitem{HagLiSei}
{\sc R.~Hagger, M.~Lindner}, and {\sc M.~Seidel:}
Essential pseudospectra and essential norms of band-dominated operators,
\textit{J.\ Math.\ Anal.\ Appl.\@}
\textbf{437}
(2016),
255--291.




\bibitem{KellerLenzWojciechowskiBook}
{\sc M.~Keller, D.~Lenz} and {\sc R.~Wojciechowski}:
{\it Graphs and Discrete Dirichlet Spaces},
Grundlehren der mathematischen Wissenschaften, 358, Springer, 2021.




\bibitem{Shargo08}
{\sc E.~Shargorodsky}:
On the level sets of the resolvent norm of a linear operator,
{\it Bulletin of the LMS} {\bf 40} (2008), 493--504.

\bibitem{Shargo09}
{\sc E.~Shargorodsky:}
On the definition of pseudospectra,
{\it Bull. London Math. Soc.} {\bf 41} (2009), 524--534.


\bibitem{TrefEmbBook}
{\sc L.~N.~Trefethen} and {\sc M.~Embree}:
{\it Spectra and Pseudospectra: The Behavior of Nonnormal Matrices and Operators},
Princeton University Press, Princeton, NJ, 2005.


\end{thebibliography}
\end{document}